\documentclass[11pt]{amsart}
\usepackage{amsfonts,amsmath,amssymb,amsthm}
\usepackage[margin=2.7cm,top=2.55cm,bottom=2.55cm]{geometry}
\usepackage[backend=biber,style=alphabetic,sorting=anyt,
  maxbibnames=99,giveninits=true,isbn=false,url=false,doi=false]{biblatex}
\newbibmacro{linktitle}[1]{\iffieldundef{doi}
    {\iffieldundef{eprint}
      {\iffieldundef{url}{#1}{\href{\thefield{url}}{#1}}}
      {\href{https://arxiv.org/abs/\thefield{eprint}}{#1}}}
    {\href{https://doi.org/\thefield{doi}}{#1}}}
\DeclareFieldFormat*{title}{\usebibmacro{linktitle}{\mkbibemph{#1}}}
\DeclareFieldFormat[article]{volume}{\mkbibbold{#1}}
\DeclareFieldFormat{pages}{#1}
\renewbibmacro{in:}{\ifentrytype{article}{}{\printtext{\bibstring{in}\intitlepunct}}}
\appto{\bibsetup}{\emergencystretch=1em}
\usepackage{xcolor}
\usepackage{longtable}
\usepackage{enumitem}
\setlist[itemize]{label=\tiny$\bullet$,leftmargin=1.6em,itemsep=1pt,topsep=3pt}
\usepackage{hyperref}
\newcommand\R{\mathbb R}
\newcommand\dist{\mathrm{dist}}
\newcommand\Det{\mathrm{Det}}
\newcommand\dd{\mathrm{d}}
\newcommand\dx{\,\dd x}
\newcommand\dtheta{\,\dd\theta}

\newcommand\curl{\mathrm{curl}\,}
\newcommand\II{\mathrm{II}}
\newcommand\Eplate{E}
\newcommand\CC{ContiDondlClamped}
\newtheorem{theorem}{Theorem}[section]

\newtheorem{lemma}[theorem]{Lemma}

\theoremstyle{remark}
\newtheorem{remark}[theorem]{Remark}
\numberwithin{equation}{section}

\title[Logarithmic bounds for confined sheets]{Logarithmic lower bounds \\ for confined thin elastic sheets}
\author{Sergio Conti and Patrick Dondl}
\makeatletter
\def\@setauthors{\medskip
  \begin{center}\normalfont
  {\scshape Sergio Conti$^{1}$ and Patrick Dondl$^{2}$}\\[2mm]
  {\footnotesize\itshape
  $^1$\,Institut f\"ur Angewandte Mathematik, Universit\"at Bonn, 53115 Bonn, Germany\\[1mm]
  $^2$\,Fakult\"at f\"ur Mathematik und Physik, Universit\"at Freiburg, 79104 Freiburg, Germany\\}
  \end{center}}
\makeatother
\date{December 22, 2026}
\begin{document}

\begin{abstract}
If the boundary of a thin elastic disk is mapped into a ball which is smaller than the disk, then its geometrically nonlinear plate energy at thickness $h$ is at least $c\,h^2\log\frac1h$. This is a lower bound for the confinement problem of Conti and Maggi (2008), and implies a conjecture by Brandman, Kohn and Nguyen (2013) on the energy of a disk whose boundary is held on a non-planar cone.
The key new ingredient is a lobe functional for the gradient of $\frac12(|u|^2-|x|^2)$.
Confinement forces the gradient of this
scalar function to wind once around a fixed disk, for mollifications of the deformation on a wide range of scales.
The analytic treatment builds upon techniques we developed for clamped cones.
This work was carried out with the assistance of the AI models Claude Opus 5.5, Opus 5.6  and Fable 5.2.  We announce the main results  and sketch their proofs. They have been formally verified in Lean~4.
\end{abstract}

\maketitle

\section{Introduction}\label{sec:intro}

In geometrically nonlinear plate theory the energy of a deformation $u\in W^{2,2}(B_1;\R^3)$ of the unit disk at (scaled) thickness $h>0$ is
\begin{equation}\label{eq:E}
 \Eplate_h(u):=\int_{B_1}\dist^2(Du,O(2,3))+h^2|D^2u|^2\dx,
\end{equation}
with $O(2,3):=\{F\in \R^{3\times 2}: F^TF=\mathrm{Id}\}$, see  \cite{Ciarlet,FJM,FJM06}.
The confinement problem deals with the optimal energy
under the condition that $u$ takes values in a ball $B_r\subset\R^3$,
\begin{equation}
 m(r,h):=\inf \{\Eplate_h(u): u\in W^{2,2}(B_1;B_r)\}.
\end{equation}
A typical example, and a good visualization, is obtained by crumpling a paper sheet, a problem that has attracted considerable attention in the physics literature \cite{BenAmarPomeau,LobkovskyEtAl,Witten}.

Obviously $m(r,h)=0$ for $r\ge 1$. From the derivation of plate theory \cite{FJM} one obtains $m(r,h)\ge c(r)h^2$ for any $r<1$ and
from developability of $W^{2,2}$ isometric immersions \cite{Kirchheim,Pakzad} one obtains $\liminf_{h\to0} h^{-2} m(r,h)=\infty$ in the same range (see \cite[Section~1.4]{ContiMaggi}).
For $1>r>1/2$ a simple construction based on a thin developable cone shows that $m(r,h)\le C(r)h^2\log\frac1h$.
For any $r>0$, the upper bound $m(r,h)\le C(r)h^{5/3}$ was obtained
in \cite{ContiMaggi}.
We prove here that $h^2\log\frac1h$  is a lower scaling bound for $r<1$, therefore fully determining the scaling in the regime $r\in (1/2,1)$ and $h\to0$.
As the upper bound indicates, in this regime confinement is closely related to the study of conical deformations. A d-cone is a map $u_c(\rho e^{i\theta})=\rho\,\Gamma(\theta)$, where $\Gamma$ is a closed curve of length $2\pi$ on the unit sphere, parametrized by arc length.
We refer to \cite{\CC} for the background and the literature.
We show here that for any non-planar d-cone, any deformation with
$u=u_c$ on $\partial B_1$ has energy at least $c\,h^2\log\frac1h$. This proves a
conjecture of Brandman, Kohn and
Nguyen \cite[Section~1.1]{BKN}
and extends our previous lower bound \cite{\CC} which required the stronger boundary data  $u=u_c$ and $Du=Du_c$ on $\partial B_1$.

We announce our results (Section~\ref{sec:results}), explain the key new idea
(Section~\ref{sec:idea}), and sketch the proof (Section~\ref{sec:sketch}). Complete proofs are not given here. The results have been formalized in Lean~4 (Section~\ref{sec:lean}). Our results focus on scaling, in particular none of them obtain the optimal prefactor.

After this work was completed, we learned that
Francesco Maggi has independently obtained
the same lower bound
$m(r,h)\ge c(r)h^2\log\frac1h$ for the confinement problem \cite{Maggi2026}.

\section{Results}\label{sec:results}

Our key result is the following.
\begin{theorem}\label{thm:confinedrim}
Let $r\in(0,1)$. There is $c>0$, depending only on $r$, such that $\Eplate_h(u)\ge c\,h^2\log\frac1h$ for any $h\in(0,1]$, any $a\in\R^3$ and any $u\in W^{2,2}(B_1;\R^3)$ with $|u-a|\le r$ on $\partial B_1$.
\end{theorem}
The hypothesis is on the trace only. By \cite[Lemma~2.3]{\CC} the theorem is equivalent to an interpolation inequality as in \cite[Theorem~2.2]{\CC}: there are $c>0$ and $C$, depending only on $r$, such that every such $u$ satisfies
\begin{equation}\label{eq:interp}
 M:=\|\dist(Du,O(2,3))\|_{L^2(B_1)}>0\qquad\text{and}\qquad\int_{B_1}|D^2u|^2\dx\ge c\log\frac1M-C .
\end{equation}
As an easy consequence we obtain a lower bound for the confinement problem.
\begin{theorem}[Confined sheets]\label{thm:confinedsheet}
Let $r\in (0,1)$. There is $c>0$, depending only on $r$, such that $m(r,h)\ge c\,h^2\log\frac 1h$ for any $h\in(0,1]$.
\end{theorem}

\begin{theorem}[Conical Dirichlet data]\label{thm:dirichlet}
Let $\Gamma\in C^2(\R/2\pi\mathbb Z;S^2)$ with $|\Gamma'|=1$ and $\kappa_g:=\Gamma''\cdot(\Gamma\times\Gamma')\not\equiv0$. There is $c>0$, depending only on $\Gamma$, such that $\Eplate_h(u)\ge c\,h^2\log\frac1h$ for any $h\in(0,1]$ and any $u\in W^{2,2}(B_1;\R^3)$ with $u=u_c$ on $\partial B_1$.
\end{theorem}

\begin{remark}\label{rem:bounds3d}
The bounds  of Theorem~\ref{thm:confinedrim}, Theorem~\ref{thm:confinedsheet} and Theorem~\ref{thm:dirichlet} can
be extended to three-dimensional elasticity using the rigidity estimate from
\cite{FJM} as done in \cite[Lemma~6.5]{ContiMaggi} or \cite[Section~8]{\CC}. We do not discuss details here.
\end{remark}

The same tools also deliver a lower bound for a sheet pushed into a cylinder, which in the literature is a frequent setting in which d-cones are encountered \cite{CerdaMahadevan98,ChaiebMeloGeminard}.
We write $u=(u',u_3)$ with $u'\in\R^2$ and recall that $W^{2,2}$ maps have a continuous representative.

\begin{theorem}[Indented sheets]\label{thm:cylinder}
Let $r\in(0,1)$ and $\ell\in(0,1)$. There is $c>0$, depending only on $r$, resp.\ $\ell$, such that $\Eplate_h(u)\ge c\,h^2\log\frac1h$ for any $h\in(0,1]$ and any $u\in W^{2,2}(B_1;\R^3)$ which satisfies one of the following conditions:
\begin{enumerate}
\item\label{thm:cylinder:a} $|u'|\le r$ and $u_3\ge u_3(0)$ on $\partial B_1$ (the rim lies in a cylinder, and not below the centre);
\item\label{thm:cylinder:b} $u_3\ge u_3(0)+\ell$ on $\partial B_1$ (the rim lies above the centre by a fixed amount).
\end{enumerate}
\end{theorem}

We finally address upper bounds.
  \begin{lemma}[Upper bound for confined sheets]\label{lem:upper}
   There is $C>0$ such that for any $r\in(\frac12,1)$ and any $h\in(0,\frac12]$ there is
   $u_h\in C^\infty(\overline B_1;B_r)$ with
   $\Eplate_h(u_h)\le \frac{C}{r-1/2}\,h^2\log\frac1h$.
  \end{lemma}
  \begin{proof}
  Let $N\ge2$ be the smallest integer with $N^{-2}\le r-\frac12$, and
  let $\Gamma$ be a circle of radius $1/N$ traversed $N$ times,
  $\Gamma(\theta):=(N^{-1}\cos N\theta,N^{-1}\sin N\theta,\sqrt{1-N^{-2}})$,  with geodesic curvature $\kappa_g=(N^2-1)^{1/2}$.
   For a cutoff $\psi\in C^\infty([0,\infty))$ with $0\le\psi(s)\le s$, $\psi=0$ near $0$ and $\psi(s)=s$ for $s\ge\frac12$ let
   $u_h:=h\psi(\rho/h)\Gamma(\theta)-\frac12 e_3$ and estimate  (as in
   \cite[Proposition~2.5]{\CC})
   $\Eplate_h(u_h)\le
   \|\kappa_g\|_2^2h^2\log\frac2h
   +C(1+\|\kappa_g\|_2^2)h^2\le CN^2h^2\log\frac1h$
   and $N^2\le 4/(r-\frac12)$.
   With $t:=h\psi(\rho/h)\in[0,1]$ and $\gamma :=(1-N^{-2})^{1/2}\ge1-N^{-2}$ we have
   $|u_h|^2=t^2-t\gamma +\frac14\le\frac14+N^{-2}<(\frac12+N^{-2})^2\le r^2$.
  \end{proof}

\begin{remark}\label{rem:otherupperbounds}
Smoothed cones also give the other upper bounds. In Theorem~\ref{thm:dirichlet} one uses the competitor of \cite[Proposition~2.5]{\CC}. In
Theorems~\ref{thm:confinedrim} and~\ref{thm:cylinder} one uses the
  map $u_h$ of Lemma~\ref{lem:upper}, with $N$ chosen such that $1/N\le r$, resp.\  $(1-N^{-2})^{1/2}\ge\ell$, since on $\partial B_1$ it satisfies $|u_h'|=1/N$ and  $u_{h,3}-u_{h,3}(0)=(1-N^{-2})^{1/2}$. Hence Theorems~\ref{thm:confinedrim},
  \ref{thm:dirichlet} and~\ref{thm:cylinder} are optimal for all values of the parameters, and
  Theorem~\ref{thm:confinedsheet} for $r\in(\frac12,1)$.
\end{remark}

\section{The lobe of a confined sheet}\label{sec:idea}

We build upon a strategy developed in \cite{\CC} for clamped cones. There, a weighted degree of the Gauss map along a circle, the \emph{lobe functional}, is fixed by the boundary data and is of order one. By Stokes' theorem it equals a weighted Gaussian curvature inside the circle for every smooth map, so that every mollification of a competitor carries weighted Gaussian curvature of order one. On many scales the strain accounts only for a small part of it, the rest is created by the mollification, and the curvature created on all scales together is bounded by the bending energy. Counting the scales gives \eqref{eq:interp}, see Section~\ref{sec:sketch}.

For a confined sheet the Gauss map carries no such information. There are no boundary data, and the sheet may be folded many times, so that the loop of normals on a circle need not have any lobe. With Dirichlet data the tangent plane on $\partial B_1$ is not prescribed either. For an isometric immersion it is that of the cone or its mirror image in the osculating plane of $\Gamma$, and a competitor may switch between the two. The new ingredient is a scalar function of the position vector whose gradient takes the place of the Gauss map.

\emph{The function $\psi_u$.} For $u:B_1\to\R^3$ let
\begin{equation}\label{eq:psi}
 \psi_u(x):=\tfrac12\big(|u(x)|^2-|x|^2\big),\qquad\nabla\psi_u=Du^Tu-x,\qquad D^2\psi_u=(Du^TDu-\mathrm{Id})+u\cdot D^2u .
\end{equation}
An isometric immersion of class $W^{2,2}$ is developable: every point has a neighbourhood, or lies on a segment with endpoints on $\partial B_1$, on which $Du$ is constant \cite{Kirchheim,Pakzad}. On such a segment,
$Du=F$ and
$u(x_0+se)=u(x_0)+sFe$ with $F^TF=\mathrm{Id}$, hence
\begin{equation*}
 \nabla\psi_u(x_0+se)=F^T\big(u(x_0)+sFe\big)-(x_0+se)=F^Tu(x_0)-x_0.
\end{equation*}
So $\nabla \psi_u$ is constant along the same segments, and $\det D^2\psi_u=0$. Directly, if $\nu$ is the normal and $\II$ the second fundamental form, then $\partial_ku\cdot\partial_{ij}u=0$ and \eqref{eq:psi} give $D^2\psi_u=(u\cdot\nu)\,\II$, hence $\det D^2\psi_u=(u\cdot\nu)^2\det\II=0$. The factor $u\cdot\nu$ is the support function of the surface. Thus $\psi_u$ behaves like the out-of-plane displacement of a F\"oppl--von K\'arm\'an isometry, and we use the lobe functional introduced in \cite[Section~5]{\CC}, applied to $\psi_u$. For  $b\in C^\infty(\R^2;\R^2)$ and $\zeta:=\curl b$ let
\begin{equation}\label{eq:lobe}
 \Lambda_\rho(\phi):=\int_0^{2\pi}b\big(\nabla\phi(\rho e^{i\theta})\big)\cdot\partial_\theta\big[\nabla\phi(\rho e^{i\theta})\big]\dtheta=\int_{B_\rho}\zeta(\nabla\phi)\det D^2\phi\dx ,
\end{equation}
where the second identity holds for $\phi$ of class $C^3$ on $\overline B_\rho$.

\emph{Confinement forces a lobe.} If $u$ is an isometric immersion, and $x\in B_1$,
the point of the tangent plane
$y\mapsto u(x)+Du(x)(y-x)$ closest to the origin is the image of
$y_x=x-Du^Tu(x)=-\nabla\psi_u(x)$, and
$|x-y_x|=|Du^Tu(x)|\le|u(x)|$. Hence, if $|u|\le r<\rho$ on $\partial B_\rho$, then on
this circle $-\nabla\psi_u(x)$ stays within distance $r$ of $x$, and winds once
around the origin. The following lemma makes this quantitative, for maps which
are nearly isometric. We write $|\cdot|_{\rm op}$ for the operator norm.
\begin{lemma}[Winding]\label{lem:winding}
Let $\rho$, $r'>0$ and $\varepsilon\ge0$ with $(1+\varepsilon)r'<\rho$, and let $v$ be of class $C^2$ near $\partial B_\rho$, with values in $\R^3$, $|v|\le r'$ and $|Dv|_{\rm op}\le1+\varepsilon$ on $\partial B_\rho$. Then the loop $\gamma(\theta):=\nabla\psi_v(\rho e^{i\theta})$ satisfies $|\gamma(\theta)+\rho e^{i\theta}|\le(1+\varepsilon)r'$, and it winds once around every $p\in\R^2$ with $|p|<\rho-(1+\varepsilon)r'$.
\end{lemma}
\begin{proof}
On $\partial B_\rho$ the vector $q:=Dv^Tv$ has $|q|\le(1+\varepsilon)r'$, and $\gamma=q-\rho e^{i\theta}$. If $|p|<\rho-(1+\varepsilon)r'$, none of the loops $-\rho e^{i\theta}+t(q-p)$, $t\in[0,1]$, pass through the origin, so $\gamma-p$ has the winding number of $-\rho e^{i\theta}$.
\end{proof}
Fix $\mu>0$ and a radial $\zeta_0\in C^\infty_c(B_\mu)$ with $\zeta_0\ge0$ and $\lambda:=\frac12\int\zeta_0\,\dd p>0$. There is a smooth field $b$ with $\curl b=\zeta_0$ which outside $B_\mu$ is the point vortex $b(p)=\frac\lambda\pi(-p_2,p_1)/|p|^2$. For this field,
\begin{equation}\label{eq:top}
 \Lambda_\rho(\psi_v)=2\lambda\qquad\text{whenever }v\text{ is as in Lemma~\ref{lem:winding} and }\rho-(1+\varepsilon)r'\ge\mu .
\end{equation}
In \cite{\CC} the lobe comes from the boundary data and exists only for non-planar cones. Here it comes from confinement alone. It has a fixed size, and it is topological, in the sense that it does not depend on what the sheet does inside $B_\rho$, and no vertex has to be located.

The function $\frac12|u|^2$ is classical in the theory of isometric embeddings \cite{HanHong,LiWang} and in curvature bounds for confined surfaces \cite{JorgeKoutroufiotis,MullerRoger}. We are not aware of a previous use of the degree of $\nabla\psi_u$, or of $\psi_u$ for maps which are only nearly isometric.

\section{Sketch of the proof}\label{sec:sketch}

We sketch the proof of \eqref{eq:interp}. The strategy is that of \cite{\CC}
as summarized at the beginning of Section~\ref{sec:idea}. The new points are the lobe, the passage from $\det D^2\psi_u$ to the curvature of the sheet, and the treatment of one error term.
We may assume that $a=0$,  $M$ is small and $\int_{B_1}|D^2u|^2\dx\le\log\frac1M$. Then $\dist(Du,O(2,3))$ is small in $L^4$ by Ladyzhenskaya's inequality, and $\sup|u|\le C$ by Morrey's. All constants depend only on $r$.

\emph{Cutoff.} Let $\mu:=\frac{1-r}5$ and $\rho:=1-\mu$. We set $U:=\chi u$, extended by $0$ to $\R^2$, with
  $\chi\in C^\infty_c(B_1;[0,1])$, $\chi=1$ on $B_{1-\mu/2}$, $|D^j\chi|\le C\mu^{-j}$.
  Since $\sup|u|\le C$ and $|Du|^2\le 4+2\dist^2(Du,O(2,3))$, we have
  $\|D^2U\|^2_{L^2}\le C(\|D^2u\|^2_{L^2(B_1)}+1)$.

\emph{Scales.} 
For $m\in\mathbb N$ let $\varepsilon_m:=2^{-m}$ and $U_m:=P_mU$, where $P_m$ is the convolution with a smooth radial kernel supported in $B_{\varepsilon_m/2}$. The kernels are iterated, in the sense that $P_m$ is $P_{m+1}$ followed by a standard mollification on the scale $\varepsilon_m$. Let $\zeta_0$, $\lambda$ be as in Section~\ref{sec:idea}. We call $m$ admissible if
\begin{equation*}
 \varepsilon_m\le\mu\qquad\text{and}\qquad\varepsilon_m^{-2}M\le\tau ,
\end{equation*}
with a small $\tau>0$ which is fixed at the end. There are at least $\frac12\log_2\frac1M-C_\tau$ admissible scales.
  For these, the averages of $|DU|^2$ on balls of radius $\varepsilon_m/2$ are at most
  $C(1+\varepsilon_m^{-2}M^2)\le C$, as needed for \cite[Lemma~4.6]{\CC} below, and in $B_\rho$ the map
  $U_m$ is a mollification of $u$.

\emph{The lobe.} Let $m$ be admissible. Averaging $|Du|_{\rm op}\le1+\dist(Du,O(2,3))$ over the kernel gives $|DU_m|_{\rm op}\le1+C\varepsilon_m^{-1}M\le1+C(\tau M)^{1/2}$ in $B_\rho$. Integrating the first inequality along the rays from the rim, where $|u|\le r$, and averaging gives $|U_m|\le r+2\mu=\rho-2\mu$ on $\partial B_\rho$. Hence \eqref{eq:top} holds for $U_m$, and with \eqref{eq:lobe} we obtain
\begin{equation}\label{eq:start}
 2\lambda=\Lambda_\rho(\psi_{U_m})=\int_{B_\rho}\zeta_0(\nabla\psi_{U_m})\det D^2\psi_{U_m}\dx .
\end{equation}

\emph{From $\psi$ to the curvature.} Let $v:=U_m$, $g:=Dv^TDv$, $n:=\partial_1v\times\partial_2v$. The tangential part of $D^2v$ is controlled by $Dg$, and the determinant of the normal part is, up to terms quadratic in $Dg$, the curvature $\Det(v):=\sum_\ell\det D^2v^\ell$ of the sheet. With $w:=(v\cdot n)^2/|n|^2$ this yields, where $|n|\ge\frac12$,
\begin{equation}\label{eq:gausspsi}
 \big|\det D^2\psi_v-w\,\Det(v)\big|\le C\big(|D^2v|\,|Dg|+|Dg|^2+|D^2v|\,|g-\mathrm{Id}|\big)+
 C(1+|D^2v|^2)|g-\mathrm{Id}|^2.
\end{equation}
On $\{|n|<\frac12\}$ we have $|g-\mathrm{Id}|\ge\frac12$, so
\eqref{eq:gausspsi} holds with $w:=0$.

\emph{Three contributions.} We insert \eqref{eq:gausspsi} in \eqref{eq:start}, where $\zeta_0(\nabla\psi_{U_m})\,w$ is bounded, and write $\Det(U_m)=P_m\Det(U)+Q_m$.
\begin{itemize}
\item \emph{The curvature $P_m\Det(U)$ of the sheet} is small. Indeed, $\Det(u)=-\frac12\curl\curl(Du^TDu-\mathrm{Id})$ in $B_1$, the metric is controlled by $M$, and the two derivatives fall on the kernel of $P_m$, so that the contribution is at most $C\varepsilon_m^{-2}M\le C\tau$.
\item \emph{The curvature $Q_m$ created by the mollification} contributes at most $C\|Q_m\|_{L^1}$. One mollification step creates at most as much curvature as the bending energy it removes, and this leads to \cite[Theorem~4.5]{\CC}
\begin{equation}\label{eq:charge}
 \sum_{m}\|Q_m\|_{L^1(\R^2)}\le C\,\|D^2U\|_2^2 .
\end{equation}
\item \emph{The error terms.} Let $V_m(x)$ be the variance of $DU$ on the ball $B_{\varepsilon_m/2}(x)$; for admissible $m$ it is bounded. Then $|D^2U_m|\le C\varepsilon_m^{-1}V_m^{1/2}$. Since $DU_m^TDU_m$ and $P_m(DU^TDU)$ differ by a covariance, we have $|g-\mathrm{Id}|\le CV_m$ and $|Dg|\le C\varepsilon_m^{-1}V_m$, up to terms controlled by $M$ as above.
The critical term is $|D^2v|\,|Dg|$, and the contribution is at most $C\tau+C\varepsilon_m^{-2}\int V_m^{3/2}\dx$. Summing over the admissible scales as in \cite[Lemma~4.6]{\CC} (where the exponent is $2$),
\begin{equation}\label{eq:threehalf}
 \sum_{m}\varepsilon_m^{-2}\int_{\R^2}V_m^{3/2}\dx\le C\,\|D^2U\|_2^2 .
\end{equation}
\end{itemize}

\emph{Counting the scales.} If $\tau$ is small enough, the terms $C\tau$ can be absorbed in the left-hand side of \eqref{eq:start}. Hence every admissible scale satisfies
\begin{equation*}
 \lambda\le C\,\|Q_m\|_{L^1(\R^2)}+C\varepsilon_m^{-2}\int_{\R^2}V_m^{3/2}\dx .
\end{equation*}
We sum over these scales. By \eqref{eq:charge} and \eqref{eq:threehalf}, $\lambda\,(\frac12\log_2\frac1M-C)\le C\|D^2U\|_2^2\le C\|D^2u\|^2_{L^2(B_1)}+C$. In particular $M>0$, and we obtain \eqref{eq:interp}.

\emph{The other lower bounds} follow by a choice of the centre $a$. In Theorem~\ref{thm:dirichlet} the curve $\Gamma$ is not a great circle, and hence lies in an open hemisphere: $\Gamma\cdot e\ge c_\Gamma>0$ for some $e\in S^2$. Then $|\Gamma-c_\Gamma e|^2\le1-c_\Gamma^2$, and Theorem~\ref{thm:confinedrim} applies with $a=c_\Gamma e$. For Theorem~\ref{thm:cylinder} we use that Theorem~\ref{thm:confinedrim} still holds if $|u-a|\le r$ on $\partial B_1$ up to a small error in $L^1$. The bound on $|U_m|$ then follows since $U_m$ is $2$-Lipschitz on $\partial B_\rho$. If the energy is small then, up to such an error, the rim lies within distance $1$ of $z:=u(0)$. The part of this unit ball allowed by~\ref{thm:cylinder:a} or~\ref{thm:cylinder:b} is contained in a ball of radius smaller than $1$, 
with centre $(1-t)z+t(0,0,z_3+1)$, $t:=\frac12(1-r^2)$, respectively $z+(0,0,\ell)$.

\section{Formal verification}\label{sec:lean}

All results of Section~\ref{sec:results} have been formalized in Lean~4 (version \texttt{4.36.0}, with Mathlib): the lower bounds and the inequality \eqref{eq:interp} for competitors of class $C^2$ up to the boundary and for competitors in $W^{2,2}$, the upper bounds for competitors of class $C^2$,
and the extension to   three-dimensional elasticity of Remark~\ref{rem:bounds3d} for competitors of class $W^{1,2}$.
The code is available at \cite{LeanCodeLogConfinement}. It contains no \texttt{sorry} and uses only the three standard axioms. It imports the formalization \cite{LeanCodeClamped} of \cite{\CC}. For Sobolev spaces
and the rigidity estimate
it uses the library of \cite{Conti2026rigidity}, whose Sobolev-space part, including the definition of weak derivatives used in our statements, builds on \cite{ArmstrongKempe2026}.

The statements are collected in three files, which import only Mathlib and define every notion they use. The first two are for plates:
{\small
  \begin{longtable}{@{}lll@{}}
\hline
& $C^2$: \texttt{StatementSmooth.lean} & $W^{2,2}$: \texttt{StatementSobolev.lean}\\*
\hline
\multicolumn{3}{@{}l}{\emph{Lower bounds}}\\
Theorem~\ref{thm:confinedrim} & \texttt{ConfinementScaling} & \texttt{ConfinementSobolev}\\
inequality \eqref{eq:interp} & \texttt{ConfinementInterpolation} & \texttt{ConfinementInterpolationSobolev}\\
Theorem~\ref{thm:confinedsheet} & \texttt{ConfinedDiscScaling} & \texttt{ConfinedDiscSobolev}\\
Theorem~\ref{thm:dirichlet} & \texttt{DirichletConeScaling} & \texttt{DirichletConeSobolev}\\
Theorem~\ref{thm:cylinder}\ref{thm:cylinder:a} & \texttt{CylinderScaling} & \texttt{CylinderSobolev}\\
Theorem~\ref{thm:cylinder}\ref{thm:cylinder:b} & \texttt{PushedSheetScaling} & \texttt{PushedSheetSobolev}\\
\multicolumn{3}{@{}l}{\emph{Upper bounds}}\\*
Lemma~\ref{lem:upper} & \texttt{ConfinedDiscUpperBound} & \\
Remark~\ref{rem:otherupperbounds}: Theorem~\ref{thm:confinedrim} & \texttt{ConfinementUpperBound} & \\
\quad Theorem~\ref{thm:dirichlet} & \texttt{DirichletConeScaling} & \\
\quad Theorem~\ref{thm:cylinder}\ref{thm:cylinder:a} & \texttt{CylinderUpperBound} & \\
\quad Theorem~\ref{thm:cylinder}\ref{thm:cylinder:b} & \texttt{PushedSheetUpperBound} & \\
\hline
\end{longtable}}
The values of $h$ are those of Section~\ref{sec:results}.  The competitor of Lemma~\ref{lem:upper} is of class $C^2$. A competitor in $W^{2,2}$ is given by its representative which is continuous on the closed disk, together with its weak derivatives up to second order, which are square integrable. The conditions on $\partial B_1$ and at the centre are imposed pointwise. The trace operator is not formalized.
The third file, \texttt{StatementThreeD.lean}, contains the bounds of
Remark~\ref{rem:bounds3d} for competitors $y\in W^{1,2}(B_1\times I_h;\R^3)$,
  $I_h=(-\frac h2,\frac h2)$
  (\texttt{Confinement3d}, \texttt{ConfinedSheet3d} and
\texttt{DirichletCone3d}). The
  conditions on $\partial B_1\times I_h$ are again formulated without traces.

The formal proof follows Section~\ref{sec:sketch}, with the iterated mollification, \cite[Theorem~4.5, Lemmas~2.3 and~4.6]{\CC} and the membrane identity taken from \cite{LeanCodeClamped}. As there, the mollification stops at a finest scale. The lobe functional is taken with a radial cut-off, as an average over the circles $\partial B_\rho$, $1-9\sigma\le\rho\le1-\sigma$ with $9\sigma\le\mu$, and the winding number is computed on each of them. 
The cut-off of $u$ is closer to $\partial B_1$. The admissible scales are restricted to $\varepsilon_m\le\sigma/2$, and at these scales the mollified maps on $B_{1-\sigma/2}$ do not see the cut-off. The bound on $\sup|u|$ is proved with the one-dimensional Sobolev inequality along rays and circles. The statements for $W^{2,2}$ follow from those for $C^2$ maps by dilation and mollification, since Theorem~\ref{thm:confinedrim} holds in the $L^1$ form of Section~\ref{sec:sketch}.

\section*{Acknowledgements}
This work was partially supported
by Deutsche Forschungsgemeinschaft (DFG) through project CRC~1720 -- 539309657
and project SPP~2256 -- 523956128.
The authors acknowledge Anthropic’s Claude for Scientists program, which provided reduced-cost access to Claude Code used in this research.

\section*{Statement on the use of artificial intelligence}
During the preparation of this work the authors used the large language models Claude
Opus 5.5, Opus 5.6 and Fable 5.2 (Anthropic), accessed through the agentic coding tool Claude Code. The models were used
(i) to assist in the development of the proofs and their strategy,
and in drafting and revising the text of the manuscript; and
(ii) to write the Lean~4 formalization, which was produced entirely by the models, with guidance from the authors on
the statements and the proof strategy.
The authors have checked all mathematical arguments
in the paper and the formal statements in the Lean code (files \texttt{StatementSmooth.lean}, \texttt{StatementSobolev.lean}
and \texttt{StatementThreeD.lean}), which
have been verified by the Lean proof checker. The authors reviewed and edited all content
produced with the assistance of the models and take full responsibility for the content of this article.

\printbibliography

\end{document}